\PassOptionsToPackage{colorlinks=true, allcolors=blue}{hyperref}
\documentclass{article}
\usepackage{graphicx} 
\usepackage{amssymb}
\usepackage{amsmath}
\usepackage{bbold}
\usepackage{booktabs}
\usepackage{geometry}
\usepackage{algorithm}
\usepackage{algpseudocode}
\usepackage{pgfplots}
\pgfplotsset{compat=1.8}
\usepgfplotslibrary{statistics}

\usepackage{amsthm}
\usepackage{xcolor}
\usepackage{multirow}
\usepackage{authblk}

\let\oldtextit\textit 
\renewcommand\emph[1]{\oldtextit{\color{RoyalBlue}#1}}
\definecolor{RoyalBlue}{cmyk}{1, 0.50, 0, 0}
\makeatletter
\def\thanks#1{\protected@xdef\@thanks{\@thanks
        \protect\footnotetext{#1}}}
\makeatother

\usepackage[colorlinks=true, allcolors=blue]{hyperref}  
\usepackage{cleveref} 

    \usepackage{aliascnt}
    
    \theoremstyle{definition}

\newtheorem{theorem}{Theorem}[section]    
    \newaliascnt{lemma}{theorem}
    \newtheorem{lemma}[lemma]{Lemma}
    \aliascntresetthe{lemma}
    
    \newaliascnt{remark}{theorem}
    \newtheorem{remark}[remark]{Remark}
    \aliascntresetthe{remark}
    
    \newaliascnt{prop}{theorem}
    \newtheorem{prop}[prop]{Proposition}
    \aliascntresetthe{prop}
    \crefname{prop}{proposition}{propositions}
    \Crefname{prop}{Proposition}{Propositions}
    
    \newaliascnt{conj}{theorem}
    
    \aliascntresetthe{conj}
    \newaliascnt{example}{theorem}
    \newtheorem{example}[example]{Example}
    \aliascntresetthe{example}
    
    \newaliascnt{corollary}{theorem}
    \newtheorem{corollary}[corollary]{Corollary}
    \aliascntresetthe{corollary}

\title{Geometry of Products of Skew-Symmetric Matrices}
\author[1]{Jeong-Hoon Ju}
\author[2]{Kisun Lee}

\affil[1]{Department of Mathematical Sciences,
University of Copenhagen\\
2100 Copenhagen, Denmark\\
\texttt{\href{mailto:jeonghoon.ju@math.ku.dk}
{jeonghoon.ju@math.ku.dk}}}

\affil[2]{Department of Mathematical Sciences,
Korea Advanced Institute of Science and Technology (KAIST)\\
Daejeon 34141,
Republic of Korea\\
\texttt{\href{mailto:kisunl@kaist.ac.kr}
{kisunl@kaist.ac.kr}}}

\date{}

\begin{document}

\maketitle
\begin{abstract}
We study the geometry of skew-symmetric matrix factorization varieties, the Zariski closures of sets of products of a given number of skew-symmetric matrices. We use numerical implicitization to estimate degrees and find candidate defining equations by interpolation, using the varieties' linear symmetries to reduce the size of the interpolation matrices. For products of two skew-symmetric matrices, the interpolation equations yield a reduced Cayley-Hamilton identity. We prove that the entries of this identity generate the defining ideal and determine the number and degrees of its minimal generators. Through an incidence variety constructed over a flag variety, we relate these factorization varieties to nilpotent orbit closures. We establish Cohen-Macaulayness and derive an explicit degree formula using this relation. For products of three or more skew-symmetric matrices, we determine the defining ideals in all remaining cases. As a computational byproduct, we identify additional linear symmetries of factorization varieties beyond conjugation, congruence, and scalar multiplication.
\end{abstract}


\medskip


\section{Introduction}

Structured matrix factorization concerns expressing a matrix as a product of matrices from a prescribed class. For example, a generic $n\times n$ complex matrix can be expressed as a product of $\lfloor \frac{n}{2}\rfloor+1$ Toeplitz matrices \cite{ye-lim-toeplitz}. Similar factorization problems have been studied for circulant, Hankel, and other structured matrices \cite{huhtanen-peramaki,ye-matrix-decompositions}. The geometry arising from products of matrix subspaces was also studied in \cite{huhtanen-matrix-subspaces}.

The notion of structured matrix \emph{factorization length} was recently introduced in the context of algebraic geometry \cite{ju2026structured}. Let $M_n=\mathbb{C}^{n\times n}$ and let $\mathcal{X}\subset M_n$ be an affine variety representing a prescribed matrix structure. Consider the multiplication map $\mathcal{X}^r\to M_n$ with $(A_1,\dots,A_r)\mapsto A_1\cdots A_r$. The structured matrix factorization length of a matrix $X$ with respect to $\mathcal{X}$ is the smallest number of factors from $\mathcal{X}$ whose product is $X$. By taking the Zariski closure of the image of the multiplication map, one obtains the \emph{factorization variety}
\begin{equation*}
\mu_r(\mathcal{X}):=\overline{\{A_1\cdots A_r\mid A_1,\dots,A_r\in\mathcal{X}\}}.
\end{equation*}
The smallest $r$ for which $X$ belongs to $\mu_r(\mathcal{X})$ is the corresponding border factorization length. The dimensions of factorization varieties associated with several classical matrix structures were determined in \cite{ju2026structured}, which also discusses numerical approaches to computing their degrees. For the dimensions in the skew-symmetric case, see \Cref{tab:skew_defining_equations}.

In this paper, we take a further step by determining the degrees and defining ideals of factorization varieties associated with skew-symmetric matrices. Our approach combines numerical implicitization \cite{chen-kileel-numerical-implicitization}, symmetry computations \cite{biaggi2026computing}, and interpolation to discover candidate equations and geometric structures that guide our proofs. For $r=2$, interpolation in small cases led us to a reduced Cayley-Hamilton identity that we prove for all $n\geq3$. We describe this computational process in \Cref{sec:computational-roadmap}.

Let $\Lambda_n=\{A\in M_n\mid A^\top=-A\}$ denote the space of skew-symmetric matrices. The spectral properties of products of skew-symmetric matrices have been studied since \cite{stenzel1922}; see also \cite{laffey-alternating,kressner-liu-structured}. While the Jordan canonical forms of products of two skew-symmetric matrices are known, the defining ideals and degrees of their Zariski closures remain open questions. Unlike the affine linear factorization varieties associated with bidiagonal, tridiagonal, and companion matrix structures \cite{ju2026structured}, skew-symmetric factorization varieties exhibit nonlinear geometry with rich spectral structures and symmetries.

We determine the defining ideals and degrees of $\mu_r(\Lambda_n)$ for all $n$ and $r$ (see \Cref{tab:skew_defining_equations}). For $r=2$, the generators admit a uniform description. For every $n\geq3$, letting $m=\lfloor\frac{n}{2}\rfloor$, we introduce a reduced characteristic polynomial $q_X(t)$ of degree $m$ and prove that
\begin{equation*}
\mathbf{I}(\mu_2(\Lambda_n))=
\begin{cases}
\langle\text{entries of }q_X(X)\rangle,& n=2m,\\
\langle\text{entries of }Xq_X(X)\rangle,& n=2m+1.
\end{cases}
\end{equation*}
In particular, these ideals are prime, and their coordinate rings are Cohen-Macaulay (see \Cref{thm:r2-scheme}).

The key to our proof is an incidence construction over a flag variety that relates $\mu_2(\Lambda_n)$ to a nilpotent orbit closure. The number of compatible flags over a generic matrix coincides with the product of the degrees of the reduced characteristic coefficients. This coincidence, along with a degree comparison between the two varieties, allows us to prove the equality of ideals. The same geometric construction also provides an explicit degree formula from which we develop an exact algorithm for computing $\deg\mu_2(\Lambda_n)$ (see \Cref{thm:r2-degree}).

For products of three or more skew-symmetric matrices, we complete the classification of the factorization varieties and determine their defining ideals. We also investigate their linear symmetries, identifying additional symmetries beyond those naturally obtained by matrix multiplication.

This work illustrates how computational experiments can reveal algebraic and geometric structures that lead to mathematical proofs. We expect that a similar approach can be useful in studying other algebraic varieties.

The rest of the paper is organized as follows. \Cref{sec:preliminaries} introduces the notation and recalls the results on intersection theory and nilpotent orbit closures used in \Cref{sec:two-matrices}. In \Cref{sec:computational-roadmap}, we describe our computational approach. \Cref{sec:two-matrices} studies products of two skew-symmetric matrices, including their spectral description, defining ideals, and degrees. \Cref{sec:three-or-more} deals with products of three or more skew-symmetric matrices. In \Cref{sec:symmetries}, we investigate additional linear symmetries of the factorization varieties.

\begin{table}[H]
\centering
\small
\caption{Defining equations and linear symmetries for products of skew-symmetric matrices with $n\geq3$. The variety dimensions come from the classification in \cite{ju2026structured}. The fourth column gives the dimension of the symmetry Lie algebra or a lower bound on it (see \Cref{sec:symmetries}). The standard symmetries contribute $n^2$ dimensions. Boldface highlights the four exceptional cases in \Cref{prop:exceptional-symmetries} and the cases $(6,2)$ and $(8,2)$ where scalar shears account for the observed increase.}
\label{tab:skew_defining_equations}
\renewcommand{\arraystretch}{1.25}
\setlength{\tabcolsep}{4pt}
\begin{tabular*}{\linewidth}{@{\extracolsep{\fill}}c c c c l@{}}
\toprule
$(n,r)$ & $\dim \mu_r(\Lambda_n)$ & $\deg$ &  $\dim\mathfrak{g}$ & Defining equations \\
\midrule
$(n,1)$ & $\frac{n(n-1)}{2}$ & $1$ & $\frac{3n^4+n^2}{4}$ & $X+X^\top=0$ \\
\midrule
$(3,2)$ & $5$ & $6$ & $\mathbf{17}$ & \Cref{ex:r2n345} \\
$(4,2)$ & $10$ & $14$ & $\mathbf{52}$ & \Cref{ex:r2n345} \\
$(5,2)$ & $18$ & $190$ & $25$ & \Cref{ex:r2n345} \\
$(6,2)$ & $27$ & $800$ & $\mathbf{72}$ & \Cref{thm:r2-scheme} \\
$(7,2)$ & $39$ & $18060$ & $49$ & \Cref{thm:r2-scheme} \\
$(8,2)$ & $52$ & $119784$ & $\mathbf{128}$ & \Cref{thm:r2-scheme} \\
$n\geq9\text{ odd},\ r=2$ & $n^2-\frac{3n-1}{2}$ & \Cref{thm:r2-degree} & $\geq n^2$ & \Cref{thm:r2-scheme} \\
$n\geq10\text{ even},\ r=2$ & $n^2-\frac{3n}{2}$ & \Cref{thm:r2-degree} & $\geq 2n^2$ & \Cref{thm:r2-scheme} \\
\midrule
$n\geq 5$ odd, $r\geq 3$ & $n^2-1$ & $n$ & $2n^2-1$ & \Cref{thm:r3} \\
\midrule
$n\geq 8$ even, $r\geq 3$ & $n^2$ & $1$ & $n^4$ & \Cref{thm:r3} \\
\midrule
$(3,3)$ & $7$ & $9$ & $\mathbf{10}$ & \Cref{prop:remaining} \\
$(3,r)$, $r\geq 4$ & $8$ & $3$ & $17$ & \Cref{thm:r3} \\
\midrule
$(4,3)$ & $13$ & $22$ & $\mathbf{17}$ & \Cref{prop:r3n4} \\
$(4,4)$ & $15$ & $6$ & $16$ & \Cref{prop:remaining} \\
$(4,r)$, $r\geq5$ & $16$ & $1$ & $256$ & \Cref{thm:r3} \\
\midrule
$(6,3)$ & $35$ & $12$ & $36$ & \Cref{prop:remaining} \\
$(6,r)$, $r\geq4$ & $36$ & $1$ & $1296$ & \Cref{thm:r3} \\
\bottomrule
\end{tabular*}
\end{table}

\section{Preliminaries}\label{sec:preliminaries}

\paragraph{Notation.} We work over $\mathbb{C}$. Let $R=\mathbb{C}[x_{ij}\mid 1\leq i,j\leq n]$ be the coordinate ring of $M_n$. For an affine variety $\mathcal{X}\subset M_n$, we write $\mathbf{I}(\mathcal{X})$ for its vanishing ideal and $\mathbb{C}[\mathcal{X}]=R/\mathbf{I}(\mathcal{X})$ for its coordinate ring. We write $\langle f_1,\dots,f_r\rangle$ for the ideal generated by $f_1,\dots,f_r$ and $[M]f$ for the coefficient of a monomial $M$ in a polynomial or formal power series $f$. For a nonnegatively graded $\mathbb{C}$-algebra $\mathcal{A}$ with finite-dimensional graded pieces, we write $H_{\mathcal{A}}(t)=\sum\limits_{j\geq0}\dim_{\mathbb{C}}(\mathcal{A}_j)t^j$ for its Hilbert series. We denote by $\mathfrak{S}_m$ the symmetric group on $\{1,\dots,m\}$.

\paragraph{Degrees and intersection numbers.} For a projective variety $Z$, let $[Z]$ denote its fundamental class. If $\alpha$ is a class of codimension $\dim Z$, we write $\int_Z\alpha$ for the degree of the zero-cycle class $\alpha\cap[Z]$. If $\mathcal{X}$ is an affine cone of dimension $d>0$ and $h$ is the hyperplane class on $\mathbb{P}(\mathcal{X})$, then
\[\deg\mathcal{X}=\deg\mathbb{P}(\mathcal{X})=\int_{\mathbb{P}(\mathcal{X})}h^{d-1}.\]
In particular, if $q:Y\to\mathbb{P}(\mathcal{X})$ is a proper dominant generically finite morphism of degree $e$ between irreducible projective varieties, then $q_\star[Y]=e[\mathbb{P}(\mathcal{X})]$. The projection formula gives $\int_Y(q^\star h)^{d-1}=e\deg\mathcal{X}$ \cite[Section~2.5, Proposition~2.5(c) and Example~2.5.2(d)]{fulton2013intersection}.

\paragraph{Chern and Segre classes.} Let $E$ be a vector bundle of rank $s$ on a smooth projective variety $Z$. The projective bundle $\pi:\mathbb{P}(E)\to Z$ parametrizes lines in the fibers of $E$. For $\xi=c_1(\mathcal{O}_{\mathbb{P}(E)}(1))$, the $j$-th Segre class of $E$ is given by $s_j(E)=\pi_\star(\xi^{s-1+j})$ for $j\geq0$. We use the Chern and Segre polynomials
\[c_z(E)=\sum_{j=0}^s c_j(E)z^j\ \text{and}\ s_z(E)=\sum_{j=0}^{\dim Z}s_j(E)z^j=c_z(E)^{-1}\]
in the polynomial ring $\mathrm{CH}^*(Z)[z]$ where $\mathrm{CH}^*(Z)$ denotes the Chow ring of $Z$. Their values at $z=1$ are the total Chern and Segre classes, respectively \cite[Sections~3.1 and~3.2]{fulton2013intersection}. For a short exact sequence of vector bundles $0\to E'\to E\to E''\to0$, the Whitney sum formula gives $c_z(E)=c_z(E')c_z(E'')$ \cite[Section~3.2, Theorem~3.2(e)]{fulton2013intersection}.

\paragraph{Nilpotent orbit closures.} For a partition $\lambda=(\lambda_1,\dots,\lambda_s)$ of $n$, let $\mathcal{O}_\lambda$ be the orbit of a nilpotent matrix with Jordan block sizes $\lambda_1,\dots,\lambda_s$ under the conjugation action of $\mathrm{GL}_n$. Its Zariski closure is called the nilpotent orbit closure of type $\lambda$. Write $\lambda'_j=|\{i\mid\lambda_i\geq j\}|$ for the parts of the conjugate partition. The centralizer of a matrix in $\mathcal{O}_\lambda$ has dimension $\sum\limits_{i,j}\min(\lambda_i,\lambda_j)=\sum\limits_j(\lambda'_j)^2$, since the space of maps intertwining two Jordan blocks has dimension equal to the smaller block size. Thus $\dim\overline{\mathcal{O}_\lambda}=n^2-\sum\limits_j(\lambda'_j)^2$ by orbit-stabilizer dimension formula. The following rank conditions characterize the orbit closure \cite[Introduction]{10.1007/978-1-4612-3660-3_9}: $X\in\overline{\mathcal{O}_\lambda}$ if and only if $\mathrm{rank}(X^j)\leq\sum\limits_{i=1}^s\max\{\lambda_i-j,0\}$ for $1\leq j\leq n$.

\section{Computational roadmap}\label{sec:computational-roadmap}

We study the image of the multiplication map $(A_1,\dots,A_r)\mapsto A_1\cdots A_r$ with $A_1,\dots,A_r\in\Lambda_n$ using symbolic-numeric hybrid computations. Numerical implicitization gives access to invariants, e.g.\ degree, dimension, Hilbert function, of a parametrized variety, even when its defining equations are not accessible \cite{chen-kileel-numerical-implicitization,lee-asymptotic-rank-census}. To find equations, we interpolate the points sampled from the variety. The interpolation matrices can be large, but the symmetries of the image split the space of candidate equations into smaller subspaces, and we can interpolate each separately. This is the role of representation theory in our computation; for related approaches to finding equations and studying defining ideals, see \cite{aholt-oeding-trifocal,duff-korotynskiy-leykin-pajdla-compatible-triples,hauenstein-ikenmeyer-landsberg-border-rank}. Our computations proceed as follows.

\begin{enumerate}
    \item \textbf{Symmetry detection.} By the definition of the skew-symmetric factorization variety, conjugation and scalar multiplication preserve it when $r$ is even, while congruence and scalar multiplication preserve it when $r$ is odd. We compute the Lie algebra of infinitesimal linear symmetries using the method in \cite{biaggi2026computing} and find additional symmetries in several cases. We explain some of these symmetries in \Cref{sec:symmetries}.
    \item \textbf{Numerical implicitization.} To compute degrees, we intersect the product image with a general affine-linear slice of complementary dimension. We use homotopy continuation and monodromy \cite{10.1093/imanum/dry017} in the larger cases, and count distinct points in the image. For $r=2$, the numerical counts for $n=7$ and $n=8$ were $18060$ and $119784$, respectively, both matching the exact degrees in \Cref{tab:skew-degrees-timing}. For $n=9$, the run reached the three-day time limit after finding $321644$ distinct image points, which is only a lower bound.

    \item \textbf{Interpolation with symmetry.} We evaluate homogeneous monomials on sampled products and compute the kernel of the evaluation matrix. Each column of the evaluation matrix corresponds to a monomial. We group the columns whose monomials acquire the same multiplicative factor under every scaling in the symmetry group. We call this factor, which depends on the scaling parameters, the \emph{weight} of the monomial. Since each of these scalings preserves the variety, the defining ideal is invariant under these scalings. Since distinct weights are linearly independent functions of the scaling parameters, the sum of the terms of each weight must vanish separately. Thus, instead of computing the kernel of one large evaluation matrix, we build a smaller matrix for each weight using only that weight's monomials and compute its kernel independently. A numerical kernel gives candidate equations; it does not by itself show that the equations vanish identically or generate the defining ideal.

    \begin{example}
    For $\mu_2(\Lambda_6)$, diagonal conjugation splits the $82251$ quartic monomials into $4251$ weight spaces. Therefore, the largest evaluation matrix has $891$ columns instead of $82251$. For $\mu_3(\Lambda_4)$, the symmetry computation detects independent scaling of the symmetric and skew-symmetric parts (see \Cref{prop:exceptional-symmetries}) beyond congruence. Using this symmetry, we split the space of quartic polynomials into five bidegree spaces, reducing the number of columns of the largest evaluation matrix from  $3876$ to $1320$.
    \end{example}

    \item \textbf{From candidate equations to proofs.} We use the candidate equations from interpolation to look for matrix identities and conjecture about the defining ideal. For $r=2$, the candidate equations suggest the reduced Cayley-Hamilton identity, and the spectral description and a comparison with a nilpotent orbit closure prove it for every $n$ (see \Cref{thm:r2-scheme}). The exact computations in \texttt{Macaulay2} \cite{M2} verify the properties of the candidate ideals in small cases. For example, for $(n,r)=(4,3)$ we check that the candidate quartics generate a prime ideal using \texttt{Macaulay2} (see \Cref{prop:r3n4}).
\end{enumerate}

The computations described above ran on 32 CPU cores and 128 GB of memory with a wall-time limit of three days. The code for the computation is available at
\begin{center}
\url{https://github.com/klee669/skew-factorization}    
\end{center}

\section{Products of two skew-symmetric matrices}\label{sec:two-matrices}

The computations summarized in the preceding section suggest matrix equations for $\mu_2(\Lambda_n)$. We begin by describing the eigenvalues of a general product of two skew-symmetric matrices. This description gives the defining equations and leads to an incidence variety for computing the degree.

\subsection{Spectral description}\label{sec:spectral-description}

The cases $n=1,2$ are immediate. For every $r\geq1$, we have $\mu_r(\Lambda_1)=\{0\}$, while $\mu_r(\Lambda_2)=\mathbb{C}I_2$ if $r$ is even and $\mu_r(\Lambda_2)=\Lambda_2$ if $r$ is odd. These are linear spaces of degree one. Therefore, we focus on $n\geq3$ throughout the paper. 

We first describe the spectrum of a general matrix in $\mu_2(\Lambda_n)$. The Jordan forms of products of two skew-symmetric matrices were classified in \cite{stenzel1922}. We prove the corresponding description of the Zariski closure using the dimension formula in \cite[Theorem 4.11]{ju2026structured}. This description is the starting point for our incidence variety construction and for proving the defining ideal.

\begin{theorem}\label{thm:r2}
    Let $n\geq 3$.
    \begin{enumerate}
        \item If $n=2m$, then $\mu_{2}(\Lambda_{n})$ is the Zariski closure of the set of diagonalizable matrices whose eigenvalues are $\lambda_{1},\lambda_{1},\dots,\lambda_{m},\lambda_{m}$ where $\lambda_1,\dots,\lambda_m$ are pairwise distinct.
        \item If $n=2m+1$, then $\mu_{2}(\Lambda_{n})$ is the Zariski closure of the set of diagonalizable matrices whose eigenvalues are $0,\lambda_{1},\lambda_{1},\dots,\lambda_{m},\lambda_{m}$ with each pairwise distinct and nonzero $\lambda_{i}$.
    \end{enumerate}
\end{theorem}
\begin{proof}
    Instead of investigating the spectrum of $AB$, we construct matrices with the desired spectral structure and take their Zariski closure. We show that it is contained in $\mu_2(\Lambda_n)$ and has the same dimension.

    First, assume that $n=2m$. Let $D$ be the $n\times n$ diagonal matrix $D=\mathrm{diag}(\lambda_1I_2,\dots, \lambda_m I_2)$ where all $\lambda_i$'s are pairwise distinct. Since $\lambda_iI_2=J(-\lambda_i J)$ where $J=\begin{bmatrix}
        0&1\\-1&0
    \end{bmatrix}$, $D$ is a product of two skew-symmetric matrices. Moreover, for $X=AB$ with $A,B\in \Lambda_n$ and any $g\in \mathrm{GL}_n$, we have $gXg^{-1}=(gAg^\top)(g^{-\top}Bg^{-1})$. Therefore, every matrix conjugate to $D$ is in $\mu_2(\Lambda_n)$.

    The same argument holds for $n=2m+1$ with $D=\mathrm{diag}(0,\lambda_1I_2,\dots, \lambda_mI_2)$ where the $\lambda_i$ are pairwise distinct and nonzero. Therefore, in both the even and odd cases, the Zariski closure of the locus described in the statement is contained in $\mu_2(\Lambda_n)$. We denote this Zariski closure by $D_n$.

    We define the regular map $\phi:\mathrm{GL}_n\times \mathbb{C}^m\to M_n$ with $(g,\lambda_1,\dots, \lambda_m)\mapsto gDg^{-1}$. As the closure of the image of $\phi$, $D_n=\overline{\mathrm{im}\phi}$ is irreducible. For generic choice of $\lambda_1,\dots, \lambda_m$, the centralizer of $D$ has dimension $2n$ when $n=2m$ since it is isomorphic to $(\mathrm{GL}_2)^m$, and dimension $2n-1$ when $n=2m+1$ since it is isomorphic to $\mathrm{GL}_1\times (\mathrm{GL}_2)^m$. Therefore,
\begin{equation*}
\dim D_n=\begin{cases}
        n^2+m-2n, & \text{if }n=2m,\\
n^2+m-(2n-1), & \text{if }n=2m+1,
    \end{cases}
\end{equation*}
This gives $\dim D_n=n^2-\left\lfloor\frac{3n}{2}\right\rfloor$, which agrees with $\dim \mu_2(\Lambda_n)$.

    Finally, $\mu_2(\Lambda_n)$ is also irreducible as it is the closure of the image of the multiplication map. Since $D_n$ is a closed irreducible subvariety of $\mu_2(\Lambda_n)$ with the same dimension, $\mu_2(\Lambda_n)=D_n$.
\end{proof}

Although not every product of two skew-symmetric matrices is diagonalizable, the spectral description on the dense subset suffices to derive polynomial identities on the entire factorization variety.

For $X\in M_n$, we let $\chi_X(t)$ be the characteristic polynomial of $X$, i.e.\ $\chi_X(t)=\det(tI_n-X)$. We write $e_i(X)$ for its elementary symmetric coefficients, so $\chi_X(t)=\sum\limits_{i=0}^n(-1)^ie_i(X)t^{n-i}$ with $e_0(X)=1$. Let $m=\lfloor\frac{n}{2}\rfloor$. We define the \emph{reduced characteristic polynomial}
\begin{equation}\label{eq:qXt}
q_X(t)=t^m+a_1(X)t^{m-1}+\cdots+a_m(X)
\end{equation}
where the coefficients are recursively defined by
\begin{equation*}
a_i(X)=\frac{1}{2}\left((-1)^ie_i(X)-\sum_{j=1}^{i-1}a_j(X)a_{i-j}(X)\right)
\end{equation*}
for $1\leq i\leq m$. This recurrence ensures that the first $m$ coefficients after the leading coefficient of $\chi_X(t)$ agree with those of $q_X(t)^2$ in the even case and $tq_X(t)^2$ in the odd case. This uniquely determines each $a_i(X)$ as a homogeneous polynomial of degree $i$ in the entries of $X$.

\begin{remark}
One might ask why we do not simply define $q_X(t)$ as the square root of $\chi_X(t)$ in the even case. These square roots need not be polynomials for arbitrary $X\in M_n$. Our definition ensures that the coefficients of $q_X(t)$ are polynomial functions on the entire ambient space $M_n$. This part is essential for studying the defining ideal of $\mu_2(\Lambda_n)$.
\end{remark}

On the spectral locus of \Cref{thm:r2}, the characteristic polynomial is $\prod\limits_{i=1}^m(t-\lambda_i)^2$ in even size and $t\prod\limits_{i=1}^m(t-\lambda_i)^2$ in odd size. By the uniqueness of the coefficient matching, we have $q_X(t)=\prod\limits_{i=1}^m(t-\lambda_i)$ in both cases. Since $X$ is diagonalizable there, it follows that $q_X(X)=0$ when $n=2m$ and $Xq_X(X)=0$ when $n=2m+1$. Since the entries of these identities are polynomials in the entries of $X$ and vanish on the dense spectral locus, they vanish on $\mu_2(\Lambda_n)$. In \Cref{thm:r2-scheme}, we show that they generate the defining ideal.

\subsection{Incidence variety}

We use the eigenspaces in \Cref{thm:r2} to construct an incidence variety and express $\deg \mu_2(\Lambda_n)$ as an intersection number on a flag variety. This intersection number is used to find the defining ideals of $\mu_2(\Lambda_n)$ and to compute its degree. Related incidence constructions appear in the deformation theory of nilpotent orbit closures; see \cite{1360004236960112000}.

Suppose first that $n=2m$. By \Cref{thm:r2}, a generic $M\in \mu_2(\Lambda_n)$ is diagonalizable with distinct eigenvalues $\lambda_1,\dots, \lambda_m$, each having a $2$-dimensional eigenspace. Let $E_1,\dots, E_m$ denote the eigenspaces. Each permutation $\sigma\in\mathfrak{S}_m$ of the eigenspaces determines a \emph{flag} of subspaces
\begin{equation*}
0\subset E_{\sigma(1)}\subset E_{\sigma(1)}\oplus E_{\sigma(2)}\subset\cdots\subset E_{\sigma(1)}\oplus\cdots\oplus E_{\sigma(m)}=\mathbb{C}^n.
\end{equation*}
Each subspace is preserved by $M$, and the induced action of $M$ on each successive $2$-dimensional quotient is scalar multiplication.

For $n=2m+1$, a generic $M\in\mu_2(\Lambda_n)$ has a $1$-dimensional zero eigenspace $E_0$ and $2$-dimensional eigenspaces $E_1,\dots,E_m$ corresponding to distinct nonzero eigenvalues by \Cref{thm:r2}. For $\sigma\in\mathfrak{S}_m$, we place $E_0$ first and order the remaining eigenspaces as follows.
\begin{equation*}
0\subset E_0\subset E_0\oplus E_{\sigma(1)}\subset\cdots\subset E_0\oplus E_{\sigma(1)}\oplus\cdots\oplus E_{\sigma(m)}=\mathbb{C}^n.
\end{equation*}

We use flags instead of eigenspace decompositions to cover even the cases in which eigenvalues may coincide and matrices may no longer be diagonalizable. For each $n$, we define a sequence
\begin{equation*}
(d_1,\dots,d_k)=
\begin{cases}
(2,\dots,2), & \text{if }n=2m \text{ and } k=m,\\
(1,2,\dots,2), & \text{if } n=2m+1 \text{ and } k=m+1
\end{cases}
\end{equation*}
and the space of flags
\begin{equation*}
Fl_n:=\{F=(0=V_0\subset V_1\subset \cdots \subset V_k=\mathbb{C}^n)\mid \dim  (V_i/V_{i-1})=d_i\}.
\end{equation*}
A basis $v_1,\dots,v_n$ of $\mathbb{C}^n$ is said to be \emph{adapted} to $F$ if $V_i=\mathrm{span}(v_1,\dots,v_{d_1+\cdots+d_i})$ for each $i$. We say that $F$ is \emph{compatible} with $M$ if (a) $M$ preserves each subspace, that is,  $M(V_i):=\{Mv\mid v\in V_i\}\subset V_i$ and (b) $M$ induces scalar multiplication on each $2$-dimensional quotient $V_i/V_{i-1}$. When $n=2m+1$, we additionally require $M|_{V_1}=0$.

The \emph{incidence variety} is defined by
\begin{equation*}
Y_n:=\{(F,M)\in Fl_n\times M_n\mid F\text{ is compatible with }M\}.
\end{equation*}
It has a natural projection $p_n:Y_n\to M_n$ with $(F,M)\mapsto M$.

\begin{prop}
    The image of $p_n$ is $\mu_2(\Lambda_n)$, and a generic $M\in \mu_2(\Lambda_n)$ has exactly $m!$ preimages.
\end{prop}
\begin{proof}
    Choose a basis adapted to $F$. A matrix compatible with $F$ is block upper triangular with diagonal blocks $\lambda_1I_2,\dots, \lambda_mI_2$ when $n=2m$, and $0,\lambda_1I_2,\dots, \lambda_mI_2$ when $n=2m+1$. The strict upper blocks are arbitrary.

    If some of the diagonal scalars coincide, perturb them to pairwise distinct values (and to nonzero values in the odd case), while keeping the strictly upper blocks fixed. The product of the linear factors corresponding to the diagonal scalars annihilates the matrix by compatibility with the flag; hence the matrix is diagonalizable when these scalars are pairwise distinct. The resulting matrices belong to the generic spectral locus of \Cref{thm:r2} and converge to the original matrix. Since $\mu_2(\Lambda_n)$ is closed, $p_n(Y_n)\subset \mu_2(\Lambda_n)$.

    Conversely, every matrix in the generic spectral locus of \Cref{thm:r2} admits a compatible flag, so this dense subset of $\mu_2(\Lambda_n)$ is contained in $p_n(Y_n)$. The incidence variety $Y_n$ is closed in $Fl_n\times M_n$, and since $Fl_n$ is projective, the projection to $M_n$ has closed image. Hence, $\mu_2(\Lambda_n)\subset p_n(Y_n)$.

    For each matrix in this generic spectral locus, every invariant subspace is the direct sum of its intersections with the eigenspaces. As each $2$-dimensional quotient $V_i/V_{i-1}$ has scalar multiplication action, each $2$-dimensional quotient corresponds to one entire $2$-dimensional eigenspace. This means that compatible flags are exactly those obtained by ordering the eigenspaces. When $n=2m+1$, the first subspace has to be the $1$-dimensional zero eigenspace. Thus, for any $n$, there are exactly $m!$ compatible flags.
\end{proof}

We realize $Y_n$ as the total space of a vector bundle over $Fl_n$. On a standard affine chart of $Fl_n$, each flag is represented by a block lower triangular matrix with identity diagonal blocks of sizes $d_1,\dots,d_k$. Counting the entries in the strictly lower blocks gives $\dim Fl_n=\sum\limits_{i<j}d_id_j$. Fix a flag $F\in Fl_n$, and let $W_F$ be the set of matrices $M$ compatible with $ F$. In a basis adapted to $F$, the matrices in $W_F$ have $\dim Fl_n$ entries in strictly upper blocks and $m$ scalar blocks $\lambda_1I_2,\dots,\lambda_mI_2$ on the diagonal, preceded by a zero block of size $1$ when $n$ is odd. Therefore, $W_F$ is a ($\dim Fl_n+m$)-dimensional linear subspace of $M_n$.

Let $G=\mathrm{GL}_n$, let $F_0$ be the standard flag in $Fl_n$, and let $P$ be its stabilizer in $G$. Then $Fl_n=G/P$, and $P$ acts on $W_{F_0}$ by conjugation. The map $G\times_P W_{F_0}\to Y_n$ with $[g,M]\mapsto(gF_0,gMg^{-1})$ is well defined since $(g,M)\sim(gp,p^{-1}Mp)$ for $p\in P$. On each standard chart, choose a matrix $g(F)$ whose columns form an adapted basis and vary algebraically with $F$. The local inverse sends $(F,M)$ to $[g(F),g(F)^{-1}Mg(F)]$. Any two such choices differ by right multiplication by an element of $P$, so the local inverses agree on overlaps. Thus, $Y_n$ is the total space of the vector bundle $\mathcal{E}_n=G\times_P W_{F_0}$ over $Fl_n$.

Let $\pi:\mathbb{P}(\mathcal{E}_n)\to Fl_n$ be the bundle projection and let $\xi=c_1(\mathcal{O}_{\mathbb{P}(\mathcal{E}_n)}(1))$. The projectivized incidence map to $\mathbb{P}(\mu_2(\Lambda_n))$ has generic degree $m!$, and the ambient hyperplane class pulls back to $\xi$. By the definition of the Segre classes, $\pi_\star(\xi^{\dim Fl_n+m-1+j})=s_j(\mathcal{E}_n)$ for $j\geq0$. Applying the projection formula to the incidence map and then pushing forward along $\pi$ gives
\begin{equation}\label{eq:incidence-degree}
m!\deg \mu_2(\Lambda_n)=\int_{\mathbb{P}(\mathcal{E}_n)}\xi^{\dim \mu_2(\Lambda_n)-1}=\int_{Fl_n}s_{\dim Fl_n}(\mathcal{E}_n).
\end{equation}

Consider the surjective map $\varphi:\mathcal{E}_n\to Fl_n\times\mathbb{C}^m$ given by $(F,M)\mapsto(F,(\lambda_1,\dots,\lambda_m))$, which extracts the diagonal scalars of $M$ in an adapted basis. For instance, when $n=6$, the map on the fiber over $F$ is given in an adapted basis by
\begin{equation*}
\begin{bmatrix}
\lambda_1I_2&\star&\star\\
0&\lambda_2I_2&\star\\
0&0&\lambda_3I_2
\end{bmatrix}
\mapsto(\lambda_1,\lambda_2,\lambda_3).
\end{equation*}
Since each $\lambda_i$ is the scalar by which $M$ acts on the corresponding two-dimensional quotient, this map is well-defined independently of the choice of adapted basis.

We identify the kernel of this map with the cotangent bundle $\Omega_{Fl_n}$ over $Fl_n$. Let $\mathfrak{p}\subset M_n$ be the Lie algebra of $P$ and let $\mathfrak{u}$ be the space of strictly block upper triangular matrices. The fiber of $\ker\varphi$ over $F_0$ is $\mathfrak{u}$, so $\ker\varphi=G\times_P\mathfrak{u}$. Since $T_{F_0}Fl_n\cong M_n/\mathfrak{p}$, dualizing the quotient map identifies $T_{F_0}^\vee Fl_n$ with the annihilator of $\mathfrak{p}$ in $M_n^\vee$. Under the nondegenerate trace pairing, this annihilator corresponds to
\[\mathfrak{p}^\perp=\left\{N\in M_n\mid \mathrm{tr}(NA)=0\text{ for all }A\in\mathfrak{p}\right\}=\mathfrak{u}.\]
Indeed, $NA$ is strictly block upper triangular for $N\in\mathfrak{u}$ and $A\in\mathfrak{p}$, and $\dim\mathfrak{u}=\dim M_n-\dim\mathfrak{p}$. The trace pairing is invariant under conjugation, so the identification is $P$-equivariant. Passing to associated bundles gives $\Omega_{Fl_n}\cong G\times_P\mathfrak{u}=\ker\varphi$ and hence the exact sequence
\begin{equation}\label{eq:ses}
 0\to\Omega_{Fl_n}\to \mathcal{E}_n\to\mathcal{O}_{Fl_n}^{\oplus m}\to0.
 \end{equation}
This short exact sequence plays a key role in establishing the ideal-theoretic defining equations and deriving the degree formula. Since $\mathcal{O}_{Fl_n}^{\oplus m}$ is trivial, the Whitney sum formula applied to \eqref{eq:ses} gives $c_z(\mathcal{E}_n)=c_z(\Omega_{Fl_n})$ and hence $s_z(\mathcal{E}_n)=s_z(\Omega_{Fl_n})$.

\subsection{Ideal-theoretic defining equations}

The reduced Cayley-Hamilton equations give polynomial relations that products of two skew-symmetric matrices satisfy, but it remains to show that they generate the defining ideal. Let $J_n$ be the ideal generated by these equations. Our goal is to show that the natural surjection $R/J_n\to R/\mathbf{I}(\mu_2(\Lambda_n))$ between the coordinate rings is an isomorphism. Our argument involves a degree comparison with a \emph{nilpotent orbit closure} obtained by setting the reduced characteristic coefficients to zero. We first isolate the commutative-algebra argument underlying this strategy.

\begin{lemma}\label{lem:weighted-length}
Let $\mathcal{A}\to\mathcal{B}$ be a surjective graded homomorphism of finitely generated nonnegatively graded $\mathbb{C}$-algebras with $\mathcal{A}_0=\mathcal{B}_0=\mathbb{C}$. Suppose that $\mathcal{B}$ is a standard graded domain of dimension $d$ and degree $D$. Let $h_1,\dots,h_d\in \mathcal{A}$ be homogeneous of positive degrees $w_1,\dots,w_d$, and assume that
\begin{equation*}
\dim_{\mathbb{C}} \mathcal{A}/\langle h_1,\dots,h_d\rangle= w_1\cdots w_d\cdot D<\infty.
\end{equation*}
Then $\mathcal{A}\to \mathcal{B}$ is an isomorphism, and $\mathcal{A}$ is finite free over the polynomial subalgebra $\mathbb{C}[h_1,\dots,h_d]$. In particular, $\mathcal{A}$ is Cohen-Macaulay.
\end{lemma}
\begin{proof}
Lifting a homogeneous basis of $\mathcal{A}/\langle h_1,\dots,h_d\rangle$ shows, by induction on degree, that $\mathcal{A}$ is finite over $\mathbb{C}[h_1,\dots, h_d]$. The same holds for $\mathcal{B}$. Since $\dim \mathcal{B}=d$, the images of $h_1,\dots, h_d$ in $\mathcal{B}$ are algebraically independent. Thus, $\mathbb{C}[h_1,\dots,h_d]$ is a polynomial ring in $d$ variables, embedded in both $\mathcal{A}$ and $\mathcal{B}$.

Since $\mathcal{B}$ is finite over the weighted polynomial ring $\mathbb{C}[h_1,\dots,h_d]$, we have
\begin{equation*}
\deg \mathcal{B}=\lim_{t\to1}(1-t)^dH_\mathcal{B}(t)=\frac{\mathrm{rank}_{\mathbb{C}[h_1,\dots,h_d]}\mathcal{B}}{w_1\cdots w_d}.
\end{equation*}
Therefore, $\mathrm{rank}_{\mathbb{C}[h_1,\dots,h_d]}\mathcal{B}=w_1\cdots w_d\cdot D$. Writing $\delta_j$ for the degree of the $j$-th lifted basis element, we obtain graded surjections
\begin{equation*}
\bigoplus_{j=1}^{w_1\cdots w_d\cdot D}\mathbb{C}[h_1,\dots,h_d](-\delta_j)\to\mathcal{A}\to\mathcal{B}.
\end{equation*}
The composite has kernel of $\mathbb{C}[h_1,\dots, h_d]$-rank zero. A submodule of a free module over a domain is torsion-free, so this kernel is zero, and hence both surjections are isomorphisms. Freeness over $\mathbb{C}[h_1,\dots, h_d]$ also proves the Cohen-Macaulayness.
\end{proof}

Although the isomorphism in \Cref{lem:weighted-length} suffices to establish the equality of ideals, the lemma additionally provides freeness and Cohen-Macaulayness. Returning to the case $n=6$, setting the diagonal scalars in a compatible matrix to zero gives
\begin{equation*}
M=\begin{bmatrix}
0&A&B\\
0&0&C\\
0&0&0
\end{bmatrix}
\end{equation*}
with $A,B,C\in M_2$. For generic choices of these blocks, we have $\mathrm{rank}(M)=4$, $\mathrm{rank}(M^2)=2$, and $M^3=0$, so $M$ has Jordan type $(3,3)$. This motivates the following definition.

Let
\begin{equation*}
\mathcal{N}_n=\begin{cases}
\overline{\mathcal{O}_{(m,m)}},&\text{if }n=2m,\\
\overline{\mathcal{O}_{(m+1,m)}},&\text{if }n=2m+1
\end{cases}
\end{equation*}
For the corresponding partition $\lambda$, the dimension formula in \Cref{sec:preliminaries} gives
\begin{equation*}
\dim \mathcal{N}_n=\dim \mathcal{O}_\lambda=n^2-\sum_j(\lambda'_j)^2=2\dim Fl_n.
\end{equation*}

\begin{lemma}\label{lem:nilpotent-degree-comparison}
We have
\begin{equation*}
\deg \mathcal{N}_n=m!\deg \mu_2(\Lambda_n).
\end{equation*}
\end{lemma}
\begin{proof}
The exact sequence \eqref{eq:ses} identifies $\Omega_{Fl_n}$ with the kernel of the bundle map $\mathcal{E}_n\to\mathcal{O}_{Fl_n}^{\oplus m}$. Its total space consists of the pairs $(F,M)$ satisfying $M(V_i)\subset V_{i-1}$ for every $i$.

For such a pair, we have $M^k=0$ and $M^j(\mathbb{C}^n)\subset V_{k-j}$ for $1\leq j\leq k$. Hence, $\mathrm{rank}(M^j)\leq\dim V_{k-j}$. This upper bound equals the rank of the $j$-th power of a nilpotent matrix of Jordan type $(m,m)$ if $n=2m$, and of Jordan type $(m+1,m)$ if $n=2m+1$. Since the closure of a nilpotent orbit is characterized by upper bounds on the ranks of matrix powers, the image of the restriction of $p_n$ to $\Omega_{Fl_n}$ lies in $\mathcal{N}_n$.

Let $M$ be in the dense orbit of $\mathcal{N}_n$. When $n=2m$, the inclusions $V_i\subset\ker M^i$ and the equality $\dim\ker M^i=2i=\dim V_i$ force $V_i=\ker M^i$, and these subspaces give a flag satisfying the required inclusions. When $n=2m+1$, we have $\mathrm{im}M^m\subset V_1$, hence $V_1=\mathrm{im}M^m$ by dimension. The inclusions $M^{i-1}(V_i)\subset V_1$ give $V_i\subset (M^{i-1})^{-1}(V_1)$. Since $V_1\subset\mathrm{im}M^{i-1}$, we have
\begin{equation*}
\dim(M^{i-1})^{-1}(V_1)=\dim\ker M^{i-1}+\dim V_1=2i-1=\dim V_i.
\end{equation*}
Thus, $V_i=(M^{i-1})^{-1}(V_1)$ for $1\leq i\leq m+1$, and these subspaces form a flag satisfying $M(V_i)\subset V_{i-1}$. Thus, the restriction of $p_n$ to $\Omega_{Fl_n}$ contains the dense orbit in its image and has a single point over each matrix in this orbit. Since the restriction is proper, its image is $\mathcal{N}_n$, and it is birational. The restriction has generic degree $1$ whereas the incidence map on $\mathcal E_n$ has generic degree $m!$.

The induced map $\mathbb{P}(\Omega_{Fl_n})\to\mathbb{P}(\mathcal{N}_n)$ is also birational, and the ambient hyperplane class pulls back to the tautological hyperplane class. By the projection formula, the definition of Segre classes, and \eqref{eq:ses},
\begin{equation*}
\deg \mathcal{N}_n=\int_{Fl_n}s_{\dim Fl_n}(\Omega_{Fl_n})=\int_{Fl_n}s_{\dim Fl_n}(\mathcal{E}_n).
\end{equation*}
The result follows from \eqref{eq:incidence-degree}.
\end{proof}

We combine two lemmas. On $\mu_2(\Lambda_n)$, setting $a_1=\cdots=a_m=0$ forces all eigenvalues to vanish where $a_1,\dots,a_m$ are the coefficients of the reduced characteristic polynomial. \Cref{lem:nilpotent-degree-comparison} shows that the resulting nilpotent orbit closure has the degree $m!\deg\mu_2(\Lambda_n)$ needed in \Cref{lem:weighted-length} because $a_i$ has degree $i$. The proof below shows that this degeneration of the reduced Cayley-Hamilton identity is exactly the ideal of $\mathcal{N}_n$.

\begin{theorem}\label{thm:r2-scheme}
Let $n\geq3$, $m=\lfloor \frac{n}{2}\rfloor$, and let $X=(x_{ij})$ be the generic matrix over $R=\mathbb{C}[x_{ij}\mid 1\leq i,j\leq n]$. Define
\begin{equation*}
J_n=\begin{cases}
 \langle\text{entries of }q_X(X)\rangle,&\text{if }n=2m,\\
 \langle\text{entries of }Xq_X(X)\rangle,&\text{if }n=2m+1,
\end{cases}
\end{equation*}
where $q_X$ is the reduced characteristic polynomial \eqref{eq:qXt}. Then, $J_n=\mathbf{I}(\mu_2(\Lambda_n))$. In particular, $J_n$ is prime and $R/J_n$ is Cohen-Macaulay.
\end{theorem}
\begin{proof}
    Let $\mathcal{A}=R/J_n$ and $\mathcal{B}=R/\mathbf{I}(\mu_2(\Lambda_n))$. Since the reduced Cayley-Hamilton equations vanish on the dense spectral locus of \Cref{thm:r2}, they vanish on $\mu_2(\Lambda_n)$. Thus, $J_n\subset\mathbf{I}(\mu_2(\Lambda_n))$, giving a natural graded surjection $\mathcal{A}\to \mathcal{B}$.

    Substituting $t=\frac{1}{z}$ into the reduced characteristic polynomial \eqref{eq:qXt} gives $z^m q_X(\frac{1}{z})=\sum\limits_{i=0}^m a_i(X)z^i$ where $a_0=1$. The coefficient matching in the definition of $q_X$ gives $\left(\sum\limits_{i=0}^m a_i(X)z^i\right)^2
\equiv\det(I_n-zX)\pmod{z^{m+1}}$ by matching coefficients. Let $\lambda_1,\dots,\lambda_n$ be the eigenvalues of $X$ counted with algebraic multiplicity. Taking the formal logarithm of $\det(I_n-zX)$, we have
\begin{equation*}
\log\det(I_n-zX)=\sum_{i=1}^n\log(1-z\lambda_i)=-\sum_{i=1}^n\sum_{j\geq1}\frac{\lambda_i^jz^j}{j}=-\sum_{j\geq1}\frac{z^j}{j}\sum_{i=1}^n\lambda_i^j=-\sum_{j\geq1}\frac{\mathrm{tr}(X^j)}{j}z^j.
\end{equation*}
Consequently,    
\begin{equation*}
\sum_{i=0}^m a_i(X)z^i\equiv\exp \left(-\frac{1}{2}\sum_{j\geq1}\frac{\mathrm{tr}(X^j)}{j}z^j\right)\pmod{z^{m+1}}.
\end{equation*}
    Differentiating with respect to $z$ and comparing coefficients gives
    \begin{equation*}
i a_i=-\frac{1}{2}\sum_{j=1}^ia_{i-j}\mathrm{tr}(X^j).
\end{equation*}
    Combining this recurrence with the usual Newton identities gives
    \begin{equation*}
\langle a_1,\dots,a_s\rangle=\langle\mathrm{tr}(X),\dots,\mathrm{tr}(X^s)\rangle=\langle e_1,\dots,e_s\rangle
\end{equation*}
    for every $1\leq s\leq m$ where $e_i$ is the $i$th elementary symmetric polynomial in the eigenvalues of $X$ as in \Cref{sec:spectral-description}.

    Setting $a_1=\cdots=a_m=0$ reduces the defining matrix equations of $J_n$ to $X^m=0$ when $n=2m$ and $X^{m+1}=0$ when $n=2m+1$. More precisely,
    \begin{equation*}
J_n+\langle a_1,\dots,a_m\rangle=\begin{cases}\langle \text{entries of }X^m,e_1,\dots,e_{m-1}\rangle,&n=2m,\\
    \langle \text{entries of }X^{m+1},e_1,\dots,e_m\rangle,&n=2m+1.
    \end{cases}
\end{equation*}
    In the even case, $e_m$ is redundant since, modulo $e_1,\dots,e_{m-1}$, Newton identities express $e_m$ as a scalar multiple of $\mathrm{tr}(X^m)$.

    By \cite[Theorem 1]{weyman-nilpotent}, these are the defining ideals of $\mathcal{N}_n$. Equivalently, $\mathcal{A}/\langle a_1,\dots,a_m\rangle\cong\mathbb{C}[\mathcal{N}_n]$. Moreover, $\mathcal{N}_n$ is Cohen-Macaulay, as type-A nilpotent orbit closures have rational singularities in characteristic zero; see \cite[Theorem 3]{weyman-nilpotent}.

    Since $\dim \mathcal{N}_n=2\dim Fl_n$, choose general linear forms $\ell_1,\dots,\ell_{2\dim Fl_n}$ forming a homogeneous system of parameters on $\mathbb{C}[\mathcal{N}_n]$. By Cohen-Macaulayness and \Cref{lem:nilpotent-degree-comparison},
    \begin{equation*}
    \dim_{\mathbb{C}}\mathcal{A}/\langle a_1,\dots,a_m,\ell_1,\dots,\ell_{2\dim Fl_n}\rangle=\deg \mathcal{N}_n=m!\deg \mu_2(\Lambda_n).
    \end{equation*}
    The elements $a_1,\dots,a_m,\ell_1,\dots,\ell_{2\dim Fl_n}$ are homogeneous of positive degrees $1,\dots,m,1,\dots,1$, respectively. Their number is $m+2\dim Fl_n=\dim\mathcal{B}$, and the product of their degrees is $m!$. The graded surjection $\mathcal{A}\to\mathcal{B}$ therefore satisfies the hypotheses of \Cref{lem:weighted-length}, which gives $\mathcal{A}\cong\mathcal{B}$ and the Cohen-Macaulayness of $\mathcal{A}$. The primeness of $J_n$ follows from the fact that $\mathcal{B}$ is a domain.
\end{proof}

The proof of \Cref{thm:r2-scheme} also shows that the relation between $\mu_2(\Lambda_n)$ and $\mathcal{N}_n$ extends beyond the comparison of their degrees: the reduced characteristic coefficients define a flat family with $\mathcal{N}_n$ as its special fiber.

\begin{corollary}\label{cor:r2-flatness}
The morphism $\mu_2(\Lambda_n)\to\mathbb{C}^m$ given by $X\mapsto(a_1(X),\dots,a_m(X))$ is flat, and its fiber over the origin is $\mathcal{N}_n$ scheme-theoretically. Moreover, the Hilbert series of their coordinate rings satisfy
\begin{equation*}
H_{\mathbb{C}[\mu_2(\Lambda_n)]}(t)=\frac{H_{\mathbb{C}[\mathcal{N}_n]}(t)}{\prod\limits_{i=1}^m(1-t^i)}.
\end{equation*}
\end{corollary}
\begin{proof}
The proof of \Cref{thm:r2-scheme} shows that $\mathbb{C}[\mu_2(\Lambda_n)]$ is free over $\mathbb{C}[a_1,\dots,a_m,\ell_1,\dots,\ell_{2\dim Fl_n}]$, and hence over $\mathbb{C}[a_1,\dots,a_m]$. By the proof of \Cref{lem:weighted-length}, the elements $a_1,\dots,a_m,\ell_1,\dots,\ell_{2\dim Fl_n}$ are algebraically independent over $\mathbb{C}$. This proves flatness and shows that $a_1,\dots,a_m$ form a regular sequence. The fiber over the origin is defined by the quotient by $\langle a_1,\dots,a_m\rangle$, which is isomorphic to $\mathbb{C}[\mathcal{N}_n]$ by the proof of \Cref{thm:r2-scheme}. Since $\deg(a_i)=i$, the Hilbert series formula follows from the regular sequence.
\end{proof}

Related deformations of matrix varieties defined by polynomial identities and rank conditions have been studied in \cite{10.1007/978-1-4612-3660-3_9,1360579817819113984}. We now determine how many of the $n^2$ entries in \Cref{thm:r2-scheme} are needed to generate the defining ideal.

\begin{corollary}\label{cor:r2-minimal-generators}
The defining ideal of $\mu_2(\Lambda_n)$ has $n^2-1$ minimal homogeneous generators of degree $m$ if $n=2m$, and $n^2$ minimal homogeneous generators of degree $m+1$ if $n=2m+1$.
\end{corollary}
\begin{proof}
By \Cref{thm:r2-scheme}, all generators displayed have the same degree, so we only need to count their constant linear relations. If $n=2m+1$, any such relation reduces modulo $\langle a_1,\dots,a_m\rangle=\langle e_1,\dots,e_m\rangle$ to a relation among the entries of $X^{m+1}$ modulo $\langle e_1,\dots,e_m\rangle$. There is no such nonzero relation by the minimality assertion of \cite[Theorem 1]{weyman-nilpotent}.

If $n=2m$, the recurrence for $a_m$ gives $\mathrm{tr}(q_X(X))=0$. Conversely, a linear relation among the entries of $q_X(X)$ reduces to a linear combination of the entries of $X^m$ in $\langle e_1,\dots,e_m\rangle$. In degree $m$, modulo $\langle e_1,\dots,e_{m-1}\rangle$, this ideal is spanned by $e_m$, which is a nonzero scalar multiple of $\mathrm{tr}(X^m)$ in that quotient. By \cite[Theorem 1]{weyman-nilpotent}, the entries of $X^m$ are linearly independent modulo $\langle e_1,\dots,e_{m-1}\rangle$. Hence, the coefficients of any linear relation among the entries of $q_X(X)$ must be proportional to those of the trace relation.
\end{proof}

To illustrate the general result, we write out the defining equations explicitly in the three smallest dimensions.

\begin{example}\label{ex:r2n345}
The defining ideals for $n=3,4,5$ are as follows:
\begin{enumerate}
    \item For $n=3$, letting $Y=X-\frac{\mathrm{tr}(X)}{2}I_3$, the defining ideal of $\mu_2(\Lambda_3)$ is generated by the $2\times2$ minors of $Y$: Let $a=\begin{bmatrix}
        a_1&a_2&a_3
    \end{bmatrix}^\top$ and $b=\begin{bmatrix}
        b_1&b_2&b_3
    \end{bmatrix}^\top$, and define \begin{equation*}
A=\begin{bmatrix}
        0&-a_3&a_2\\a_3&0&-a_1\\-a_2&a_1&0
    \end{bmatrix}\; \text{and}\; B=\begin{bmatrix}
        0&-b_3&b_2\\b_3&0&-b_1\\-b_2&b_1&0
    \end{bmatrix}.
\end{equation*}
    Direct multiplication gives $AB=ba^\top-(a^\top b)I_3$ with $\mathrm{tr}(AB)=-2a^\top b$, so $Y:=X-\frac{\mathrm{tr}(X)}{2}I_3=ba^\top$ for $X=AB$. The automorphism $X\mapsto Y$ thus identifies $\mu_2(\Lambda_3)$ with the determinantal variety of $3\times 3$ matrices with rank at most $1$. 
    \item For $n=4$, letting $Y=X-\frac{\mathrm{tr}(X)}{4}I_4$, the defining ideal of $\mu_2(\Lambda_4)$ is generated by the entries of $Y^2-\frac{\mathrm{tr}(Y^2)}{4}I_4$. These entries span a $15$-dimensional space of quadratic generators.
    \item For $n=5$, the defining ideal of $\mu_2(\Lambda_5)$ is generated by the entries of $X^3-\frac{\mathrm{tr}(X)}{2}X^2+\frac{(\mathrm{tr}(X))^2-2\mathrm{tr}(X^2)}{8}X$.
\end{enumerate}
\end{example}

\subsection{Degree formula and exact computation}
We express the intersection number in \eqref{eq:incidence-degree} by coefficient extraction. For the block sizes $(d_1,\dots,d_k)$, define $n_0:=0, n_i:=d_1+\cdots+d_i$ and $B_i:=\{n_{i-1}+1,\dots,n_i\}$. The sets $B_1,\dots,B_k$ partition $\{1,\dots,n\}$ into consecutive blocks.

Let $0=U_0\subset U_1\subset\cdots\subset U_k=\mathbb{C}^n\otimes\mathcal{O}_{Fl_n}$ be the universal flag on $Fl_n$, and set $Q_i=U_i/U_{i-1}$. Let $\widetilde{Fl}_n$ be the complete flag variety. The map $\rho:\widetilde{Fl}_n\to Fl_n$ sends a complete flag $(W_0,\dots,W_n)$ to $(W_{n_0},\dots,W_{n_k})$. For each $u$, let $\mathcal{L}_u$ be the line bundle with fiber $W_u/W_{u-1}$ and set $x_u=c_1(\mathcal{L}_u^\vee)$. Thus the $x_u$ with $u\in B_i$ are the Chern roots of $\rho^\star Q_i^\vee$.

To apply \cite[Theorem~1.1]{darondeau2017universal}, we first eliminate the roots of $Q_k^\vee$, which has rank two. Set $p=n-2$ and $\xi_j=x_{p+1-j}$ for $1\leq j\leq p$, following the order in that formula.

\begin{lemma}\label{lem:degree-tools}
There is a polynomial $f_n$, symmetric in the roots of each $Q_i^\vee$ for $i<k$, such that $\rho^\star s_{\dim Fl_n}(\mathcal{E}_n)=f_n(\xi_1,\dots,\xi_p)$ and
\[\int_{Fl_n}s_{\dim Fl_n}(\mathcal{E}_n)=[t_1^{e_1}\cdots t_p^{e_p}]\left(f_n(t_1,\dots,t_p)\prod_{1\leq i<j\leq p}(t_i-t_j)\right)\]
where $e_{p-n_i+a}=n-a$ for $1\leq i<k$ and $1\leq a\leq d_i$.
\end{lemma}
\begin{proof}
The filtration of the cotangent bundle induced by the universal flag gives
\[\mathrm{gr}(\Omega_{Fl_n})=\bigoplus_{1\leq i<j\leq k}Q_i\otimes Q_j^\vee.\]
Indeed, for each $a\geq1$, the matrices in $\mathfrak{u}$ supported on blocks with $j-i\geq a$ form a $P$-stable subspace. The successive quotients give the indicated summands with $j-i=a$. On $\widetilde{Fl}_n$, the Chern roots of $\rho^\star(Q_i\otimes Q_j^\vee)$ are $x_v-x_u$ for $u\in B_i$ and $v\in B_j$. By \eqref{eq:ses} and the Whitney sum formula,
\[\rho^\star s_z(\mathcal{E}_n)=\rho^\star s_z(\Omega_{Fl_n})=\prod_{1\leq i<j\leq k}\prod_{u\in B_i,v\in B_j}\frac{1}{1-z(x_u-x_v)}.\]

The dual of the last step of the universal flag gives the exact sequence
\[0\to Q_k^\vee\to(\mathbb{C}^n)^\vee\otimes\mathcal{O}_{Fl_n}\to U_{k-1}^\vee\to0.\]
Pulling back to $\widetilde{Fl}_n$ and applying the Whitney sum formula gives $(1+x_{n-1}z)(1+x_nz)=\prod\limits_{j=1}^p(1+\xi_jz)^{-1}$. Comparing the coefficients of $z$ and $z^2$ gives $x_{n-1}+x_n=-\sum\limits_{j=1}^p\xi_j$ and 
\[x_{n-1}x_n=\left(\sum_{j=1}^p\xi_j\right)^2-\sum_{1\leq i<j\leq p}\xi_i\xi_j.\]
The coefficient of $z^{\dim Fl_n}$ in the Segre polynomial is symmetric in $x_{n-1},x_n$. Substituting these two expressions for their elementary symmetric functions gives $f_n$. The coefficient formula now follows from \cite[Theorem~1.1]{darondeau2017universal} applied to the flag of dimensions $n_1,\dots,n_{k-1}$ in $\mathbb{C}^n$.
\end{proof}

For the computation below, we retain all $n$ roots. Introduce formal variables $t_1,\dots, t_n$ and define $\Delta_n(t):=\prod\limits_{1\leq u<v\leq n}(t_v-t_u)$ and $w_n(t):=\prod\limits_{i=1}^k\prod\limits_{a=1}^{d_i}t_{n_{i-1}+a}^{d_i-a}$. Since each $d_i$ is either $1$ or $2$, we have
\begin{equation*}
w_n(t)=\begin{cases}
t_1t_3\cdots t_{2m-1},&\text{if }n=2m,\\
t_2t_4\cdots t_{2m},&\text{if }n=2m+1.
\end{cases}
\end{equation*}
Finally, define
\begin{equation}\label{eq:degree-generating-function}
    H_n(t):=[z^{\dim Fl_n}]\prod_{1\leq i<j\leq k}\prod_{u\in B_i,v\in B_j}\frac{1}{1-z(t_u-t_v)}
\end{equation}
where $[z^{\dim Fl_n}]$ is the coefficient of $z^{\dim Fl_n}$ in the formal power series at $z=0$. By construction, $H_n$ is homogeneous of degree $\dim Fl_n$ and symmetric in the variables belonging to each individual block.

\begin{theorem}\label{thm:r2-degree}
    For every $n\geq 3$ with $m=\lfloor\frac{n}{2}\rfloor$,
    \begin{equation*}
\deg \mu_2(\Lambda_n)=\frac{1}{m!}[t_1^{n-1}\cdots t_n^{n-1}](H_n(t)w_n(t)\Delta_n(t)).
\end{equation*}
\end{theorem}
\begin{proof}
The product in the proof of \Cref{lem:degree-tools} gives $\rho^\star s_{\dim Fl_n}(\mathcal{E}_n)=H_n(x_1,\dots,x_n)$. Apply \cite[Proposition~1.2]{darondeau2017universal} with all $n$ roots. Reversing the variable order to match $x_1,\dots,x_n$ changes the Vandermonde factor to $\Delta_n(t)$ and gives exponent $n-1-(d_i-a)$ for $t_{n_{i-1}+a}$ where $1\leq a\leq d_i$. Multiplying by $w_n(t)$ shifts all the target exponents to $n-1$. The formula follows from \eqref{eq:incidence-degree}.
\end{proof}

\begin{example}
For $n=4$, the blocks are $B_1=\{1,2\}$ and $B_2=\{3,4\}$, and $\dim Fl_4=4$. Thus
\begin{equation*}
H_4(t)=[z^4]\prod_{u=1}^2\prod_{v=3}^4
\frac{1}{1-z(t_u-t_v)}
\end{equation*}
where $w_4(t)=t_1t_3$. Coefficient extraction gives
\begin{equation*}
[t_1^3t_2^3t_3^3t_4^3]\left(H_4(t)t_1t_3\prod_{1\leq u<v\leq4}(t_v-t_u)\right)=28.
\end{equation*}
Therefore, $\deg \mu_2(\Lambda_4)=\frac{28}{2!}=14$.
\end{example}

\Cref{alg:skew-degree} evaluates the degree formula without multivariate expansion. Multivariate Lagrange interpolation on the nodes $1,\dots,n$ gives
\begin{equation*}
[t_1^{n-1}\cdots t_n^{n-1}](H_n(t)w_n(t)\Delta_n(t))=\sum_{\substack{\mathcal{A}=(A_1,\dots,A_k)\\|A_i|=d_i}}\frac{[z^{\dim Fl_n}]\prod\limits_{i<j}\prod\limits_{\substack{u\in A_i\\v\in A_j}}\frac{1}{1-(u-v)z}}{\prod\limits_{i<j}\prod\limits_{\substack{u\in A_i\\v\in A_j}}(u-v)}
\end{equation*}
where the sum runs over ordered partitions of $\{1,\dots,n\}$. The Vandermonde factor $\Delta_n$ eliminates evaluations with repeated coordinates, while summing over the two orders within each two-element block uses the identity $\frac{u}{u-v}+\frac{v}{v-u}=1$. For each summand, adjoining a factor $\frac{1}{1-dz}$ updates its coefficients by $C_j= C_j+dC_{j-1}$ in increasing order of $j$. Moreover, its denominator divides $V$, so the algorithm uses integer arithmetic and returns the degree after division by $m!V$.
\begin{algorithm}[ht]
\caption{Exact degree computation}
\label{alg:skew-degree}
\begin{algorithmic}[1]
\Require An integer $n\geq 3$
\Ensure $\deg \mu_2(\Lambda_n)$
\State $m=\lfloor \frac{n}{2}\rfloor$
\State $(d_1,\dots,d_k)=(2,\dots,2)$ if $n$ is even, and $(1,2,\dots,2)$ otherwise
\State $b=\sum\limits_{i<j}d_i d_j$
\State $V=\prod\limits_{1\leq u<v\leq n}(v-u)$
\State $S=0$
\ForAll{ordered partitions $\mathcal{A}=(A_1,\dots,A_k)$ of $\{1,\dots,n\}$ with $|A_i|=d_i$}
    \State $C_0= 1$
    \State $C_1,\dots,C_b= 0$
    \State $Q=1$
    \ForAll{$d\in \{u-v \mid u\in A_i, v\in A_j, i<j\}$, counted with multiplicity}
        \State $Q= Qd$
        \For{$j=1,\dots,b$ in increasing order}
            \State $C_j= C_j+dC_{j-1}$
        \EndFor
    \EndFor
    \State $S= S+\frac{V}{Q}C_b$
        \Comment{$\frac{V}{Q}$ is an integer}
\EndFor
\State \Return $\frac{S}{(m!V)}$
\end{algorithmic}
\end{algorithm}

\Cref{tab:skew-degrees-timing} reports the exact degrees of $\mu_2(\Lambda_n)$ for $3\leq n\leq12$ and the wall-clock times for evaluating the coefficient formula. For $n=9$, the exact degree is $3884328$ whereas the numerical run found $321644$ distinct points before reaching the three-day time limit. This illustrates how the geometric structure suggested by computational experiments can lead to an exact algorithm that avoids enumerating the points in a witness set. The loop in \Cref{alg:skew-degree} runs over $\frac{n!}{2^m}$ ordered partitions, and each summand requires $O(b^2)$ updates on integers of $O(b\log n)$ bits. Since $b\leq\frac{n^2}{2}$, the algorithm uses $O(\frac{n!}{2^m}n^6\log n)$ bit operations. The summands are independent, so we distributed them over the ten CPU cores of an Apple M2 Pro with 16 GB of RAM, using C++17 and GMP. The times in \Cref{tab:skew-degrees-timing} are wall-clock times for this parallel computation, so their growth in $n$ does not exactly follow the operation count.

\begin{table}[ht]
\centering
\small
\caption{Exact degrees of $\mu_2(\Lambda_n)$ and wall-clock times for evaluating the degree formula using \Cref{alg:skew-degree}.}
\label{tab:skew-degrees-timing}
\renewcommand{\arraystretch}{1.35}
\begin{tabular}{c r r}
\toprule
$n$ & $\deg \mu_2(\Lambda_n)$ & Wall time (s) \\
\midrule
 3 &                     6 & $<0.001$ \\
 4 &                    14 & $<0.001$ \\
 5 &                   190 & $<0.001$ \\
 6 &                   800 & $<0.001$ \\
 7 &               18060 & $<0.001$ \\
 8 &              119784 & $0.0018$ \\
 9 &            3884328 & $0.0524$ \\
10 &           37288440 & $0.2113$ \\
11 &        1596672000 & $8.3497$ \\
12 &       20935734336 & $40.5808$ \\
\bottomrule
\end{tabular}

\medskip
\end{table}

\section{Products of three or more skew-symmetric matrices}\label{sec:three-or-more}

For $r\geq3$, most factorization varieties are already as large as allowed: the determinant hypersurface for odd $n$ and the entire matrix space for even $n$. These cases follow from the dimension results in \cite{ju2026structured,ye-matrix-decompositions} (see \Cref{tab:skew_defining_equations}). We then determine the defining ideals in the remaining low-dimensional cases.

 \begin{prop}\label{thm:r3}
Let $r\geq3$.
\begin{enumerate}
    \item If $n=3$ and $r\geq4$, or if $n\geq5$ is odd, then $\mu_r(\Lambda_n)=\mathbf{V}(\det(X))$.    
    \item If $n\geq8$ is even, or if $n=4$ and $r\geq5$, or if $n=6$ and $r\geq4$, then $\mu_r(\Lambda_n)=M_n$.
\end{enumerate}
\end{prop}
\begin{proof}
If $n$ is odd, every skew-symmetric matrix is singular, so $\mu_r(\Lambda_n)\subset\mathbf{V}(\det(X))$. Under the conditions in the first statement, the dimension formula of \cite{ju2026structured} gives $\dim\mu_r(\Lambda_n)=n^2-1$. Since $\mathbf{V}(\det(X))$ is irreducible of dimension $n^2-1$, the inclusion is an equality.

Under the conditions in the second statement, the same dimension formula gives $\dim\mu_r(\Lambda_n)=n^2$. Since $\mu_r(\Lambda_n)$ is closed in $M_n$, we have $\mu_r(\Lambda_n)=M_n$.
\end{proof}

It remains to determine the defining ideals for $(n,r)\in\{(3,3),(4,3),(4,4),(6,3)\}$. Among these, $(4,3)$ is the only case that is not a complete intersection (see \Cref{prop:r3n4,prop:remaining}). Interestingly, the quadratic defining equations of $\mu_2(\Lambda_4)$ in \Cref{ex:r2n345} reappear as quartic defining equations of $\mu_3(\Lambda_4)$ via a quadratic map.

\begin{prop}\label{prop:r3n4}
Let $(n,r)=(4,3)$. Set $S=\frac{X+X^\top}{2},K=\frac{X-X^\top}{2}$ and \begin{equation*}
\hat{K}=
\begin{bmatrix}
0&k_{34}&-k_{24}&k_{23}\\
-k_{34}&0&k_{14}&-k_{13}\\
k_{24}&-k_{14}&0&k_{12}\\
-k_{23}&k_{13}&-k_{12}&0
\end{bmatrix}.
\end{equation*} With $Z=S\hat{K}$, the defining ideal of $\mu_3(\Lambda_4)$ is generated by the entries of $Z^2-\frac{\mathrm{tr}(Z^2)}{4}I_4$.
\end{prop}
\begin{proof}
    Consider the map $\phi:M_4\to M_4$ with $X\mapsto S\hat{K}$. Note that $K\hat{K}=-\mathrm{pf}(K)I_4$ where $\mathrm{pf}(K)=k_{12}k_{34}-k_{13}k_{24}+k_{14}k_{23}$ is the \emph{Pfaffian} of $K$. Thus, $\hat{K}=-\mathrm{pf}(K)K^{-1}$ whenever $K$ is invertible, and $\phi$ is a polynomial version of the map $X\mapsto SK^{-1}$ which transforms congruence into conjugation. Since $S$ is symmetric and $\hat{K}$ is skew-symmetric, we have $\mathrm{tr}(Z)=0$. By \Cref{ex:r2n345}, a traceless matrix $Z$ belongs to $\mu_2(\Lambda_4)$ if and only if $Z^2-\frac{\mathrm{tr}(Z^2)}{4}I_4=0$.
    
    For $X=ABC$ with $A,B,C\in\Lambda_4$, we have $S=\frac{ABC-CBA}{2}$ and $K=\frac{ABC+CBA}{2}$. Substituting these expressions into $Z=S\hat{K}$, we verify symbolically using \texttt{Macaulay2} that $Z^2-\frac{\mathrm{tr}(Z^2)}{4}I_4=0$. Hence, $\phi(\mu_3(\Lambda_4))\subset\mu_2(\Lambda_4)$, and the entries of $Z^2-\frac{\mathrm{tr}(Z^2)}{4}I_4$ vanish on $\mu_3(\Lambda_4)$. Since $Z$ is quadratic in the entries of $X$, these equations are quartic in $X$.
    
    Let $J$ be the ideal generated by these quartics. Using \texttt{Macaulay2}, we verify that $J$ is prime of dimension $13$ and degree $22$. On the other hand, $\mu_3(\Lambda_4)\subset\mathbf{V}(J)$ and $\dim\mu_3(\Lambda_4)=13$. Therefore, $\mu_3(\Lambda_4)=\mathbf{V}(J)$, and since $J$ is prime, we have $J=\mathbf{I}(\mu_3(\Lambda_4))$.
\end{proof}

A coefficient computation in \texttt{Macaulay2} shows that these entries span a $15$-dimensional space of quartics.

\begin{prop}\label{prop:remaining}
The remaining low-dimensional cases are as follows:
\begin{enumerate}
    \item $\mu_3(\Lambda_3)$ is the complete intersection defined by $\det (X)=0$ and $\det (X+X^\top)=0$.
    \item $\mu_4(\Lambda_4)$ is the hypersurface $e_3(X)^2-e_1(X)^2e_4(X)=0$.
    \item $\mu_3(\Lambda_6)$ is the hypersurface defined by $c_4^2-4c_2c_6-8c_0c_6-2c_0c_4+c_0^2=0$ where \begin{equation*}
\det (X+X^\top+t(X-X^\top)) =c_0+c_2t^2+c_4t^4+c_6t^6.
\end{equation*}
\end{enumerate}
\end{prop}
\begin{proof}
    As in the case $n=3$ of \Cref{ex:r2n345}, let $A,B,C$ be the skew-symmetric matrices associated with vectors $a,b,c\in\mathbb{C}^3$, respectively. Direct multiplication gives $AB=ba^\top-(a^\top b)I_3$ and $ABC=bu^\top-(a^\top b)C$ where $u=a\times c$. For $X=ABC$, the symmetric matrix $X+X^\top=bu^\top+ub^\top$ has rank at most $2$, giving $\det(X+X^\top)=0$. The singularity of odd-sized skew-symmetric matrices also gives $\det(X)=\det(A)\det(B)\det(C)=0$. \texttt{Macaulay2} verifies that the ideal generated by these two determinants is prime of dimension $7$. The dimension equality $\dim\mu_3(\Lambda_3)=7$ establishes the claim.

    For $(n,r)=(4,4)$, interpolation suggests the homogeneous polynomial $F(X)=e_3(X)^2-e_1(X)^2e_4(X)$. The resulting equation depends only on the characteristic coefficients of $X$. Using \texttt{Macaulay2}, we verify that $F(A_1A_2A_3A_4)=0$ for all $A_1,\dots,A_4\in\Lambda_4$, establishing the inclusion $\mu_4(\Lambda_4)\subset\mathbf{V}(F)$. The irreducibility of $F$ and the dimension equality $\dim\mu_4(\Lambda_4)=15=\dim\mathbf{V}(F)$ give the desired result. Since $\mu_4(\Lambda_4)$ is invariant under conjugation, it is natural to seek its defining equation in terms of the characteristic coefficients of $X$.
    
    For $(n,r)=(6,3)$, interpolation suggests a defining equation of degree $12$. Motivated by the congruence symmetry of $\mu_3(\Lambda_6)$, we consider the polynomial $\det(X+X^\top+t(X-X^\top))$. Since the determinant is invariant under transposition, this polynomial is even in $t$ and can be written as $c_0+c_2t^2+c_4t^4+c_6t^6$. Under the congruence $X\mapsto gXg^\top$, all four coefficients are multiplied by the same factor $\det(g)^2$. Moreover, each coefficient is homogeneous of degree $6$ in the entries of $X$. This motivates us to search for a defining equation in the space spanned by the ten quadratic monomials in $c_0,c_2,c_4,c_6$, not the full space of homogeneous polynomials of degree $12$ in $36$ variables, which has dimension $\binom{47}{12}$. Interpolation in this smaller space gives
    \begin{equation*}
F(X)=(c_4-c_0)^2-4c_6(c_2+2c_0)=0.
\end{equation*}
Using \texttt{Macaulay2}, we verify symbolically that $F(ABC)=0$ for $A,B,C\in\Lambda_6$. Hence, $\mu_3(\Lambda_6)\subset \mathbf{V}(F)$. The polynomial $F$ is irreducible and $\dim \mu_3(\Lambda_6)=35$. Consequently, $\mu_3(\Lambda_6)=\mathbf{V}(F)$.
\end{proof}

\section{Hidden symmetries}\label{sec:symmetries}

We use the symmetries to find defining equations. We now use the defining equations and geometric descriptions obtained in the preceding sections to explain these symmetries. The first computation in \Cref{sec:computational-roadmap} was the Lie algebra of linear symmetries of $\mu_r(\Lambda_n)$, computed using the infinitesimal criterion of \cite{biaggi2026computing}, and \Cref{tab:skew_defining_equations} lists the resulting dimensions for the cases we computed. Since the infinitesimal criterion is imposed at finitely many sample points, the resulting linear system provides an upper bound on the dimension of the symmetry Lie algebra when computed exactly. Numerical computations suggest these dimensions, and we establish the additional symmetries below.

\subsection{Infinitesimal symmetries}
Let $\mathcal{X}\subset M_n$ be an affine variety. The \emph{Lie algebra} of its linear symmetries is $\mathfrak{g}(\mathcal{X})=\{T\in\mathfrak{gl}(M_n)\mid D_T(\mathbf{I}(\mathcal{X}))\subset\mathbf{I}(\mathcal{X})\}$ where $D_T f(X)=\left.\frac{d}{dt}\right|_{t=0}f(X+tT(X))$. Equivalently, $T\in\mathfrak{g}(\mathcal{X})$ if and only if $T(X)\in T_X\mathcal{X}$ for every $X\in\mathcal{X}$. This infinitesimal criterion can be used to compute the symmetry Lie algebra by solving linear equations, following the approach in \cite{biaggi2026computing}.

For $\mathcal{X}=\mu_r(\Lambda_n)$ and $g\in\mathrm{GL}_n$, conjugation $X\mapsto gXg^{-1}$ preserves $\mathcal{X}$ when $r$ is even, while congruence $X\mapsto gXg^\top$ preserves $\mathcal{X}$ when $r$ is odd. Scalar multiplication preserves $\mathcal{X}$ in both cases. For even $r$, conjugation and scalar multiplication give the infinitesimal actions $X\mapsto HX-XH$ and $X\mapsto cX$ for $H\in\mathfrak{gl}_n$ and $c\in\mathbb{C}$. For odd $r$, congruence gives the infinitesimal action $X\mapsto HX+XH^\top$, which already includes scalar multiplication. In the even case, conjugation has a one-dimensional infinitesimal kernel. In the odd case, the infinitesimal congruence action is faithful. In either case, these actions give an $n^2$-dimensional Lie subalgebra of $\mathfrak{g}(\mu_r(\Lambda_n))$. We refer to these as the standard symmetries of $\mu_r(\Lambda_n)$.

We first account for the linear spaces and the determinant hypersurface in \Cref{tab:skew_defining_equations}. For $\mu_1(\Lambda_n)=\Lambda_n$, the condition $T(\Lambda_n)\subset\Lambda_n$ imposes $\dim\Lambda_n\left(n^2-\dim\Lambda_n\right)$ independent linear conditions on $T\in\mathfrak{gl}(M_n)$. This gives dimension $\frac{3n^4+n^2}{4}$. For $M_n$ itself, every linear map is an infinitesimal symmetry, giving dimension $n^4$. For the determinant hypersurface, the infinitesimal symmetries are precisely the maps $X\mapsto AX+XB$ with $A,B\in M_n$ \cite{makam-wigderson}. The kernel of this parametrization consists of the pairs $(cI_n,-cI_n)$, so the dimension is $2n^2-1$.

The computations in \Cref{tab:skew_defining_equations} suggest a systematic increase in symmetry for products of two skew-symmetric matrices of even size, as well as additional symmetries in several low-dimensional cases. We explain these phenomena separately in the following subsections.

\subsection{Scalar shear symmetries}

The spectral description in \Cref{thm:r2} suggests an additional family of linear symmetries in even dimensions since adding a scalar matrix preserves the paired eigenvalue structure.

\begin{prop}
    Let $n\geq 4$ be even. For every linear functional $\ell\in M_n^\vee$, the linear map $T_\ell:M_n\to M_n$ with $T_\ell(X)=\ell(X)I_n$, belongs to $\mathfrak{g}(\mu_2(\Lambda_n))$. Moreover, $\dim \mathfrak{g}(\mu_2(\Lambda_n))\geq 2n^2$.
\end{prop}
\begin{proof}
For a factorization $X=AB$ with generic $A,B\in\Lambda_n$, the matrix $B$ is invertible, and $B^{-1}$ is again skew-symmetric. Hence, for any linear functional $\ell\in M_n^\vee$,
\begin{equation*}
X+\varepsilon\ell(X)I_n=(A+\varepsilon\ell(X)B^{-1})B
\end{equation*}
is again a product of two skew-symmetric matrices. Thus, the infinitesimal transformations $X\mapsto\ell(X)I_n$ preserve $\mu_2(\Lambda_n)$. These transformations form an $n^2$-dimensional subspace of the symmetry Lie algebra.

Suppose that $HX-XH+cX=\ell(X)I_n$ for all $X\in M_n$. Let $\mathfrak{sl}_n=\{X\in M_n\mid \mathrm{tr}(X)=0\}$. Restricting to $X\in\mathfrak{sl}_n$ and taking the trace gives $\ell(X)=0$. Thus, $HX-XH+cX=0$ for all $X\in\mathfrak{sl}_n$. Since the endomorphism $X\mapsto HX-XH$ on $\mathfrak{sl}_n$ has trace zero, taking the trace of the endomorphism $X\mapsto HX-XH+cX$ on $\mathfrak{sl}_n$ gives $c(n^2-1)=0$. Thus, $c=0$ and $H$ commutes with every traceless matrix, so $H$ is scalar. Substituting these into the original equality gives $\ell=0$. Therefore, the subspace of scalar shears intersects the subspace of conjugation and scalar multiplication trivially, and together they give a $2n^2$-dimensional subspace.
\end{proof}

\subsection{Exceptional symmetries}

We explain the additional symmetries in the low-dimensional cases $(n,r)=(3,2),(4,2),(3,3)$ and $(4,3)$. In the cases $(n,r)=(3,2),(4,2)$, the additional symmetries arise from identifications with classical algebraic varieties, while in the cases $(3,3),(4,3)$, they arise from the bihomogeneous structure of the defining ideals obtained in the preceding section.

\begin{prop}\label{prop:exceptional-symmetries}
The dimensions of the symmetry Lie algebras in these cases are as follows:
\begin{enumerate}
    \item $\dim \mathfrak{g}(\mu_2(\Lambda_3))=17$.
    \item $\dim \mathfrak{g}(\mu_2(\Lambda_4))=52$.
    \item $\dim \mathfrak{g}(\mu_3(\Lambda_3))=10$.
    \item $\dim \mathfrak{g}(\mu_3(\Lambda_4))=17$.
\end{enumerate}
\end{prop}
\begin{proof}
\begin{enumerate}
    \item For $(n,r)=(3,2)$, recall from \Cref{ex:r2n345} that the linear transformation $T:M_3\to M_3$ with $T(X)=X-\frac{\mathrm{tr}(X)}{2}I_3$ identifies $\mu_2(\Lambda_3)$ with the variety of matrices of rank at most $1$.

    The transformations $Y\mapsto PYQ$ for $P,Q\in\mathrm{GL}_3$ preserve the rank-one cone. The pairs acting trivially are precisely $(cI_3,c^{-1}I_3)$ for $c\in\mathbb{C}^\times$. Therefore, $\dim \mathfrak{g}(\mu_2(\Lambda_3))\geq\dim (\mathrm{GL}_3\times \mathrm{GL}_3)-1=17$. To prove equality, recall that the projectivization of the rank-one cone is the Segre variety $\mathbb{P}^2\times\mathbb{P}^2\subset\mathbb{P}^8$ whose connected projective automorphism group is $\mathrm{PGL}_3\times \mathrm{PGL}_3$. Its dimension is $16$, and adding scalar multiplication on the affine cone gives $\dim \mathfrak{g}(\mu_2(\Lambda_3))=17$.

    \item For $(n,r)=(4,2)$, set $s=\frac{\mathrm{tr}(X)}{4}$ and $Y=X-sI_4$. This gives the decomposition $M_4=\mathbb{C}I_4\oplus\mathfrak{sl}_4$. By \Cref{ex:r2n345}, the defining equations depend only on $Y$ and are the entries of $Q(Y):=Y^2-\frac{\mathrm{tr}(Y^2)}{4}I_4$. Since these equations are independent of $s$, we have
    \begin{equation*}
    \mu_2(\Lambda_4)\cong\mathbb{A}^1\times\mathbf{V}(Q).
    \end{equation*}

    The action of $\mathfrak{sl}_4$ on $\bigwedge^2\mathbb{C}^4$ given by $Y(u\wedge v)=Yu\wedge v+u\wedge Yv$ realizes the isomorphism $\mathfrak{sl}_4\cong\mathfrak{so}_6$ with respect to the symmetric bilinear form induced by the wedge product. By \Cref{thm:r2}, a generic $Y\in\mathbf{V}(Q)$ is diagonalizable with eigenvalues $\lambda,\lambda,-\lambda,-\lambda$. Its induced action on $\bigwedge^2\mathbb{C}^4$ therefore has eigenvalues $2\lambda,-2\lambda,0,0,0,0$ and has rank $2$. Hence, under the identification $\mathfrak{so}_6\cong\bigwedge^2\mathbb{C}^6$, the image of $\mathbf{V}(Q)$ is contained in the variety of decomposable bivectors, namely $\mathrm{cone}(\mathrm{Gr}(2,6))$. Since both varieties are irreducible of dimension $9$, the inclusion is an equality. It follows that
    \begin{equation*}
    \mu_2(\Lambda_4)\cong\mathbb{A}^1\times\mathrm{cone}(\mathrm{Gr}(2,6)).
    \end{equation*}
    This identification reveals a much larger symmetry group than is apparent from the original matrix factorization.

    Use coordinates $(s,z)\in\mathbb{C}\oplus\bigwedge^2\mathbb{C}^6$. The action of $\mathrm{GL}_6$ on $\mathrm{cone}(\mathrm{Gr}(2,6))$ gives a $36$-dimensional symmetry algebra. The shears $(s,z)\mapsto(s+\ell(z),z)$ for $\ell\in(\bigwedge^2\mathbb{C}^6)^\vee$ give $15$ additional dimensions, and scaling the first coordinate gives one more. Thus, $\dim \mathfrak{g}(\mu_2(\Lambda_4))\geq36+15+1=52$.

    To prove equality, write a general infinitesimal linear symmetry as $L(s,z)=(as+\ell(z),sv+Az)$. For any Pl\"ucker quadric $q$, its directional derivative along $L$ is
\begin{equation*}
D_{sv+Az}q(z)=sD_vq(z)+D_{Az}q(z).
\end{equation*}
This vanishes on $\mathbb{A}^1\times \mathrm{cone}(\mathrm{Gr}(2,6))$. Since $s$ is arbitrary, $D_vq$ vanishes on $\mathrm{cone}(\mathrm{Gr}(2,6))$. Moreover, $D_vq$ is linear and $\mathrm{cone}(\mathrm{Gr}(2,6))$ spans $\bigwedge^2\mathbb{C}^6$, so $D_vq\equiv0$. As the Pl\"ucker quadrics are the coordinates of $z\wedge z$, this implies $v\wedge z=0$ for every $z\in\bigwedge^2\mathbb{C}^6$, and hence $v=0$. Therefore, every infinitesimal symmetry has the form $L(s,z)=(as+\ell(z),Az)$ with $A\in\mathfrak{g}(\mathrm{cone}(\mathrm{Gr}(2,6)))$. The connected projective automorphism group of $\mathrm{Gr}(2,6)$ is $\mathrm{PGL}_6$ \cite[Lecture~10, Theorem~10.19]{harris1992algebraic}, so $\dim \mathfrak{g}(\mathrm{cone}(\mathrm{Gr}(2,6)))=36$ after including scalar multiplication on the cone. Consequently, $\dim \mathfrak{g}(\mu_2(\Lambda_4))=1+15+36=52$.

    \item For $(n,r)=(3,3)$, write $X=S+K$ with symmetric $S=\frac{X+X^\top}{2}$ and skew-symmetric $K=\frac{X-X^\top}{2}$. By \Cref{prop:remaining}, the defining ideal is generated by $\det (X)$ and $\det (X+X^\top)$. Since $X+X^\top=2S$, the second generator can be replaced by $\det (S)$. The identity $\det(S+K)=\det((S+K)^\top)=\det(S-K)$ shows that $\det(S+K)$ contains only terms of even degree in $K$. Its total degree is three, so we can write $\det(S+K)=\det(S)+F_{1,2}(S,K)$ where $F_{1,2}$ is bihomogeneous of bidegree $(1,2)$ in $(S,K)$. The generators $\det(S)$ and $F_{1,2}$ of the defining ideal are both bihomogeneous, allowing independent scaling $(S,K)\mapsto(aS,bK)$ for all $a,b\in\mathbb{C}^\times$. While the diagonal scaling $a=b$ is already included in congruence, independent scaling of $S$ and $K$ gives one additional infinitesimal symmetry: if $HS+SH^\top=cS$ for every symmetric matrix $S$, then $H$ is scalar and induces the same scaling on $K$. This additional symmetry gives $\dim\mathfrak{g}(\mu_3(\Lambda_3))\geq9+1=10$.

    The reverse inequality follows from a coefficient computation. Let $x_1,\dots,x_9$ denote the matrix coordinates and write $D_L=\sum_{i,j=1}^9c_{ij}x_j\frac{\partial}{\partial x_i}$. Since the defining ideal is generated by the two cubics $f_1=\det(X)$ and $f_2=\det(X+X^\top)$, the map $L$ is an infinitesimal symmetry if and only if $D_L$ preserves their linear span. Comparing coefficients in $D_Lf_i=\sum_{j=1}^2b_{ij}f_j$ for $i=1,2$ gives a linear system whose solution space in the coefficients $c_{ij}$ has dimension $10$. Hence, $\dim \mathfrak{g}(\mu_3(\Lambda_3))=10$.

    \item For $(n,r)=(4,3)$, use the same decomposition $X=S+K$. By \Cref{prop:r3n4}, the defining ideal is generated by the quartics obtained from $Z^2-\frac{\mathrm{tr}(Z^2)}{4}I_4$ where $Z=S\hat{K}$. Since $\hat{K}$ depends linearly on $K$, the entries of $Z$ are bihomogeneous of bidegree $(1,1)$, and hence the defining quartics are bihomogeneous of bidegree $(2,2)$. For every such generator $F$, we have $F(aS,bK)=a^2b^2F(S,K)$. Therefore, independent scaling of $S$ and $K$ preserves $\mu_3(\Lambda_4)$. As in the $(3,3)$ case, this gives one additional dimension beyond congruence, and hence $\dim \mathfrak{g}(\mu_3(\Lambda_4))\geq16+1=17$.

    Finally, let $f_1,\dots,f_{15}$ be a basis of the quartic generators. Since they generate the defining ideal, an infinitesimal linear map $L$ preserves the ideal if and only if $D_Lf_i=\sum_{j=1}^{15}b_{ij}f_j$ for $i=1,\dots,15$ with some constants $b_{ij}$. Comparing coefficients gives a linear system whose solution space in the coefficients of $L$ has dimension $17$. Consequently, $\dim \mathfrak{g}(\mu_3(\Lambda_4))=17$.\qedhere
    \end{enumerate}

\end{proof}

\section{Conclusion}

This paper illustrates how computational exploration can go beyond discovering individual equations. In our case, the equations suggested by interpolation led to a spectral description, a comparison with nilpotent orbit closures, and a uniform description of the defining ideals. The resulting geometric constructions also enabled exact degree computations beyond the reach of our numerical experiments.

A natural question is whether a similar approach to determining degrees and defining ideals applies to other structured matrix factorization varieties, such as Toeplitz cases studied in \cite{ju2026structured}. In our preliminary attempts in the Toeplitz case, we found few additional symmetries, and so we could not sufficiently reduce the size of the interpolation matrices. This motivates the development of additional computational techniques for finding defining equations of algebraic varieties in general, particularly when symmetry alone offers limited computational advantages.

\section*{Declarations}

\subsection*{Funding}
This work was supported by the Novo Nordisk Foundation (grant NNF20OC0059939).

\subsection*{Declaration of generative AI use}
During the development of this work, the authors used ChatGPT to assist with proofs, code, and writing. The authors determined the research direction and scope and conducted the computational experiments. The authors reviewed and verified the mathematical arguments, computational results, and AI-assisted materials. The authors take full responsibility for the paper's content.

\bibliographystyle{abbrv}
\bibliography{ref}
\end{document}